\documentclass[11pt,reqno]{amsart}

\usepackage{fourier}
\usepackage{fullpage}
\usepackage{bbm}
\usepackage{enumerate}

\usepackage{amsmath,amsfonts,amssymb,mathrsfs}

\usepackage{graphicx,extpfeil}
\usepackage{indentfirst, latexsym, enumerate}
\usepackage{float}
\usepackage{epsfig,subfigure}
\usepackage{csquotes}
\usepackage{url}

\usepackage{colortbl}
\usepackage{caption}
\usepackage{bm}
\usepackage{tikz}
\usetikzlibrary{matrix,shapes,arrows,positioning,chains}
\usepackage{esint}

\title[Almost global oscillator death for Winfree models]{Almost global oscillator death for a class of Winfree models}

\author[Seung-Yeon Ryoo]{Seung-Yeon Ryoo}
\address[Seung-Yeon Ryoo]{Hausdorff Center for Mathematics, University of Bonn,
	Endenicher Allee 60, 53115 Bonn, Germany } \email{sryoo@uni-bonn.de}

\newtheorem{theorem}{Theorem}
\newtheorem{lemma}[theorem]{Lemma}

\newtheorem{proposition}[theorem]{Proposition}

\newtheorem{remark}[theorem]{Remark}

\newtheorem{definition}[theorem]{Definition}

\newcommand{\bbt} {\mathbb T}

\begin{document}
%%%%%%%%%%%%%%%%
\tikzstyle{block} = [rectangle, draw, %fill=blue!20, 
    text width=15em, text centered, rounded corners, minimum height=3em]
\tikzstyle{line} = [draw, -latex']

\date{\today}


\thanks{Acknowledgments: Partially supported by the Korea Foundation for Advanced Studies. Part of this work was conducted under the auspices of the Hyperbolic and Kinetic Equations research group at Seoul National University in the academic year 2020-2021. The author thanks Professor Myeongju Kang and Bora Moon for helpful discussions. The author consulted the AI model ChatGPT-6.2 Astra to obtain Theorem \ref{thm:general-ae-couplings}.}

\begin{abstract}
For the Winfree model, we identify a class of interaction functions, which includes those commonly considered in the literature, for which a sufficiently large coupling strength ensures complete oscillator death for Lebesgue almost every initial data; the sufficient coupling strength is given only in terms of properties of the interaction functions and the maximum magnitude of intrinsic frequencies, and is independent of the number $N$ of oscillators. Using concentration of measure and the divergence of the flow, we show that the measure of initial configurations for which confinement of the solution has not occurred by a finite time $T$ decays like in $T^{-cN}$. We also give a criterion for partial oscillator death.
\end{abstract}
\maketitle

\tableofcontents

\section{Introduction and statement of results}

Winfree introduced the following model to study synchronization in populations of biological oscillators \cite{winfree1967biological}. For $N\ge1$, write $[N]=\{1,\ldots,N\}$ and consider the initial value problem
\begin{equation}\label{GenWinfree}
	\begin{cases}
		\dot{\theta}_i(t)=\omega_i+\frac \kappa N \sum_{j=1}^N  I(\theta_j(t))S(\theta_i(t)) ,\quad t>0,\\
		\theta_i(0)=\theta_i^0,
	\end{cases}
	\quad i\in [N],
\end{equation}
for the $N$ real variables $\theta_1,\cdots,\theta_N$, where the \textit{intrinsic frequencies} $\omega_1,\cdots,\omega_N\in\mathbb{R}$, the \textit{coupling strength} $\kappa\in \mathbb{R}$, and the \textit{initial data} $\theta_1^0,\cdots,\theta_N^0\in \mathbb{R}$ are fixed parameters, and the \textit{influence function} $I:\mathbb{R}\to\mathbb{R}$ and the \textit{sensitivity function} $S:\mathbb{R}\to\mathbb{R}$ are $2\pi$-periodic Lipschitz functions. Uniqueness and global existence of solutions to \eqref{GenWinfree} again follow from the standard Cauchy-Lipschitz theory.

One can bear in mind the standard choice for the sensitivity and influence functions:
\begin{equation}\label{standard}
	S(\theta)=-\sin\theta,\quad I(\theta)=1+\cos\theta.
\end{equation}
See \cite{ryoo2026almost} for a treatment of convergence of solutions to \eqref{GenWinfree} for this choice. In this paper we ask which features of the interaction functions $I$, $S$ suffice to keep the phases bounded.

We may introduce an \emph{average influence}:
\begin{equation}\label{gen_order_parameter}
	R\coloneqq \frac 1N \sum_{j=1}^N I(\theta_j),
\end{equation}
with which \eqref{GenWinfree} can be rewritten in the mean-field form
\begin{equation}\label{GenWinfree_orderparam}
	\dot{\theta}_i=\omega_i+\kappa RS(\theta_i).
\end{equation}

We will use capital Greek letters to refer to the tuples of the corresponding lower Greek letters:
\[
\Omega\coloneqq (\omega_1,\cdots,\omega_N),\quad \Theta\coloneqq (\theta_1,\cdots,\theta_N),
\]
We will use $\|\cdot\|_\infty$ to denote the $\ell^\infty$-norm:
\[
\|\Omega\|_\infty\coloneqq \max_{i\in [N]} |\omega_i|,\quad \|\Theta\|_\infty\coloneqq \max_{i\in [N]} |\theta_i|.
\]
\begin{definition}
	Let $\Theta=(\theta_1,\cdots,\theta_N)$ be a solution to the Winfree model \eqref{GenWinfree}.
	We say that the ensemble $\Theta$ exhibits \emph{(complete) oscillator death} if
	\[
	\sup_{t\ge 0}\|\Theta(t)\|_\infty<\infty.
	\]
\end{definition}

\begin{remark}
	Our notion of oscillator death is stronger than that usually used in the literature, which typically defines oscillator death to be the phenomenon where the \emph{rotation numbers} 
	\[
	\rho_i\coloneqq\lim_{t\to\infty} \frac{\theta_i(t)}{t},\quad i\in [N],
	\]
	defined whenever the limit exists, equal zero for all $i\in [N]$.
\end{remark}

 Many of the interaction functions $I$ and $S$ considered in the literature are such that $I$ is nonnegative with a unique zero and $S$ changes sign around that zero, as in the standard choice \eqref{standard}. We quantify this by assuming (except in subsection \ref{subsec:toy}, for the point of illustration) that there exists an angle $\alpha_0\in (0,\pi)$, exponents $p,q\ge 1$, and constants $c_1,c_2>0$ and $c_3\in (0,1]$ such that
\begin{equation}\label{c_1}
	S(\theta)\le -c_1 (\pi-\theta)^p \mbox{ for }  \theta\in [\alpha_0,\pi],\quad S(\theta)\ge c_1 (\theta+\pi)^p \mbox{ for }  \theta\in [-\pi,-\alpha_0],
\end{equation}
\begin{equation}\label{c_2}
	0\le I(\theta)\le c_2 (\pi-|\theta|)^q \mbox{ for }  \theta\in [-\pi,\pi],
\end{equation}
and
\begin{equation}\label{c_3}
	\min_{|\phi|\le \max\{|\theta|,\alpha_0\}}I(\phi)\ge c_3 I(\theta)\mbox{ for }\theta\in [-\pi, \pi].
\end{equation}
Note that \eqref{c_3} is satisfied with $c_3=\frac{I(\alpha_0)}{I(0)}$ if $I$ is an even function strictly positive on $(-\pi,\pi)$ and is monotone decreasing on $[0,\pi]$; thus we may consider \eqref{c_3} to be a ``weak monotonicity condition'' on $I$. There is nothing special about the location of the zero $\pi$; it can be at any other location by translation.

These assumptions are robust under various choices one may make for $S$ and $I$. For example, in the prototypical case $S(\theta)=-\sin\theta$ and $I(\theta)=1+\cos\theta$, one would take $p=1$, $q=2$, $\alpha_0=\frac{\pi}{2}$, and $c_1$, $c_2$, and $c_3$ to be universal constants. In \cite{ariaratnam2001phase} one also considers the examples $I_n(\theta)=(1+\cos\theta)^n$ for $n\ge 1$, which satisfy \eqref{c_2} with $q=2n$ and \eqref{c_3}. Gallego, Montbri\'o, and Paz\'o \cite{gallego2017synchronization} consider the ``rectified Poisson kernel'' $I_r(\theta)=\frac{(1-r)(1+\cos\theta)}{1-2r\cos\theta+r^2}$, $r\in (-1,1)$, which satisfies \eqref{c_2} with $q=2$ and \eqref{c_3}, and many functions $I$ that are compactly supported in $(-\pi,\pi)$, which satisfy \eqref{c_2} with any $q\ge 1$. Likewise, many choices for $I$ of good kernels that approximate $\delta_{0}$ and which have a zero at $\pi$ satisfy \eqref{c_2} and \eqref{c_3}.

Our first result is the following, which gives a quantitative, initial-data dependent value for $\kappa$ which guarantees oscillator death.

\begin{theorem}\label{mainthm}
	Assume that the $2\pi$-periodic Lipschitz functions $S,I:\mathbb{R}\to\mathbb{R}$ satisfy the constraints \eqref{c_1}, \eqref{c_2}, and \eqref{c_3}. Let $\{\theta_i(t)\}_{i=1}^N$ be the solution to \eqref{GenWinfree} with parameters $\{\omega_i\}_{i=1}^N$, $\kappa$, and $\{\theta_i^0\}_{i=1}^N$, and interaction functions $S$ and $I$.  Suppose ${R_0}\coloneqq R(0)>0$ and
	\begin{equation}\label{gen_large_kappa}
		\kappa>\max\left\{\frac{2(2c_2)^{p/q}}{c_1c_3}\cdot\frac{\|\Omega\|_\infty}{{R_0}^{1+\frac pq}},\frac{2}{c_1c_3(\pi-\alpha_0)^p}\cdot \frac{\|\Omega\|_\infty}{{R_0}}\right\}.
	\end{equation}
	Then
	\begin{enumerate}[(a)]
		\item $R(t)> \frac{c_3 {R_0}}{2}$ for all $t\ge 0$, and
		\item $\sup_{t\ge 0} \theta_i(t)-\inf_{t\ge 0}\theta_i(t)<2\pi$ for all $i\in [N]$.
	\end{enumerate}
	
\end{theorem}

%Note that, compared to Corollary \ref{bestsincosmainthm} which dealt with the special case \eqref{standard}, to conclude convergence of the system in the case of general interaction functions we need to assume the strong condition that $I$ and $S$ are analytic with $S=I'$; this is a subtlety due to the {\L}ojasiewicz gradient theorem (see Proposition \ref{Loja} of subsection \ref{subsec:loja}).

For the standard choice \eqref{standard}, the coupling strength\footnote{We use the following (standard) asymptotic notation. For $P, ~Q>0$, the notations $P\lesssim Q$, $Q\gtrsim P$, $P=O(Q)$, and $Q=\Omega(P)$ mean that $P\le KQ$ for a universal constant $K\in (0,\infty)$, and $P\asymp Q$ means $(P\lesssim Q) \wedge (Q\lesssim P)$.} $\kappa\gtrsim \frac{\|\Omega\|_\infty}{{R_0}^{3/2}}$ guarantees boundedness of the solution $\{\theta_i(t)\}_{i=1}^N$; see also \cite[Theorem 14]{ryoo2026almost} for a sharper estimate.

\begin{remark}
	By the {\L}ojasiewicz gradient theorem \cite{lojasiewicz1963propriete,lojasiewicz1982trajectoires}, if the interaction functions $I$ and $S$ are real-analytic with $S=I'$ (e.g., for \eqref{standard}), oscillator death is equivalent to 
	\[
	\exists \lim_{t\to\infty} \Theta(t)\quad \mathrm{and} \quad \lim_{t\to\infty} \|\dot{\Theta}(t)\|_{\infty}=0.
	\]
	Without the real-analyticity of $S$ and $I$ and $S=I'$, it is still possible to deduce convergence of solutions from restricted initial data under weaker assumptions on $S$ and $I$, see \cite[Theorem 2.2]{ha2015emergence}.
\end{remark}

We may define the critical and pathwise critical coupling strengths as follows.
\begin{definition}\label{def:crit-IS}
	Fix a frequency vector $\Omega=\{\omega_1,\cdots,\omega_N\}\in \mathbb{R}^N$ and $2\pi$-periodic Lipschitz interaction functions $I$ and $S$.
	\begin{enumerate}[(a)]
		\item The \emph{critical coupling strength} is
		\[
		\kappa_{\mathrm{c}}(\Omega,I,S)\coloneqq \inf\left\{\kappa_*>0:
			\mathrm{for~} \kappa>\kappa_*,\mathrm{~system~}\eqref{GenWinfree}\mathrm{~admits~a~bounded~solution~for~some~initial~data~}\Theta^0
\right\}.
		\]
		\item For an initial phase vector $\Theta^0=\{\theta^0_1,\cdots,\theta^0_N\}\in \mathbb{R}^N$, the \emph{pathwise critical coupling strength} is
		\[
		\kappa_{\mathrm{pc}}(\Theta^0,\Omega,I,S)\coloneqq \inf
		\left\{\kappa_*>0:
			\mathrm{for~}\kappa>\kappa_*,\mathrm{~the~solution~}\Theta(t)
			\mathrm{~to~}\eqref{GenWinfree}\mathrm{~is~bounded}
		\right\}.
		\]
	\end{enumerate}
\end{definition}
Clearly $\kappa_{\mathrm{c}}(\Omega,I,S)\le \kappa_{\mathrm{pc}}(\Theta^0,\Omega,I,S)$. Theorem \ref{mainthm} can be summarized as follows.
\begin{theorem} For a fixed initial position vector $\Theta^0$ with $R_0>0$, a natural frequency vector $\Omega$, and $2\pi$-periodic Lipschitz interaction functions $I$ and $S$ satisfying \eqref{c_1}, \eqref{c_2}, and \eqref{c_3}, we have
	\[
	\kappa_{\mathrm{pc}}(\Theta^0,\Omega,I,S)\le  \max\left\{\frac{2(2c_2)^{p/q}}{c_1c_3}\cdot\frac{\|\Omega\|_\infty}{{R_0}^{1+\frac pq}},\frac{2}{c_1c_3(\pi-\alpha_0)^p}\cdot \frac{\|\Omega\|_\infty}{{R_0}}\right\}.
	\]
\end{theorem}

Under further conditions on $I$ and $S$, we can prove the following almost global oscillator death result.
\begin{theorem}\label{themainthm-IS}
	Assume that the $2\pi$-periodic Lipschitz functions $S,I:\mathbb{R}\to\mathbb{R}$ satisfy the constraints \eqref{c_1}, \eqref{c_2}, and \eqref{c_3}, along with the additional constraints
	\begin{equation}\label{c_4}
		S'(\theta)\ge c_4(I_*-I(\theta)), \quad \mathrm{for~a.e.~}\theta\in \mathbb{R},
	\end{equation}
	for some $I_*>0$ and $c_4>0$,
	\begin{equation}\label{c_5}
		I'(\theta)S(\theta)\ge 0,\quad \mathrm{for~a.e.~}\theta\in \mathbb{R},
	\end{equation}
	and the nondegeneracy condition
	\begin{equation}\label{c_6}
		I(\theta)>0,\quad\forall \theta\in (-\pi,\pi).
	\end{equation}
	Assume
	\[
	\kappa>\max\left\{\frac{2(2c_2)^{p/q}}{c_1c_3}\cdot\frac{\|\Omega\|_\infty}{{I_*}^{1+\frac pq}},\frac{2}{c_1c_3(\pi-\alpha_0)^p}\cdot \frac{\|\Omega\|_\infty}{{I_*}}\right\}.
	\]
	Then for Lebesgue almost every initial data $\Theta^0$, the solution $\Theta=\Theta(t)$ to \eqref{GenWinfree} satisfies the following assertions.
	\begin{enumerate}[(a)]
		\item (Uniform lower bound on the average influence) $\liminf_{t\to\infty}R(t)\ge \frac{c_3I_*}{2}$.
		\item (Oscillator death) $\limsup_{t\to\infty}\theta_i(t)-\liminf_{t\to\infty}\theta_i(t)<2\pi$ for all $i\in [N]$.
	\end{enumerate}
\end{theorem}
For example, the interaction functions considered above, namely $S(\theta)=-\sin\theta$ and $I(\theta)=I_n(\theta)$ or $I_r(\theta)$ where $I_n(\theta)=(1+\cos\theta)^n$ for $n\ge 1$ and $I_r(\theta)=\frac{(1-r)(1+\cos\theta)}{1-2r\cos\theta+r^2}$ for $r\in (-1,1)$, all satisfy \eqref{c_1}, \eqref{c_2}, \eqref{c_3}, \eqref{c_4}, \eqref{c_5}, and \eqref{c_6}.

Since the null set in Theorem \ref{themainthm-IS} may depend on $\kappa$, it does not establish the stronger bound
\[
\kappa_{\mathrm{pc}}(\Theta^0,\Omega,I,S)\le \max\left\{
\frac{2(2c_2)^{p/q}}{c_1c_3}\frac{\|\Omega\|_\infty}{I_*^{1+p/q}},
\frac{2}{c_1c_3(\pi-\alpha_0)^p}\frac{\|\Omega\|_\infty}{I_*}
\right\},
\]
for almost every $\Theta^0$. Instead, we have the following.

\begin{theorem}\label{thm:general-ae-couplings}
	Fix $\Omega\in\mathbb R^N$ and $2\pi$-periodic Lipschitz functions $I,S$ satisfying \eqref{c_1}, \eqref{c_2}, \eqref{c_3}, \eqref{c_4}, \eqref{c_5}, and \eqref{c_6}, and set
	\[
	C=\max\left\{
	\frac{2(2c_2)^{p/q}}{c_1c_3}\frac{\|\Omega\|_\infty}{I_*^{1+p/q}},
	\frac{2}{c_1c_3(\pi-\alpha_0)^p}\frac{\|\Omega\|_\infty}{I_*}
	\right\}.
	\]
	For almost every initial datum, the solution to \eqref{GenWinfree} is bounded for almost every $\kappa>C$. For every prescribed countable set $\Lambda\subset(C,\infty)$, boundedness holds simultaneously for all $\kappa\in\Lambda$ outside a single null set of initial data.
\end{theorem}
\begin{proof}
	Boundedness is a Borel condition in $(\Theta^0,\kappa)$, since it can be expressed as
	\[
	\bigcup_{m\in\mathbb N}\bigcap_{t\in\mathbb Q_{\ge0}}
	\{\|\Theta(t)\|_\infty\le m\}.
	\]
	The conclusion follows from Theorem \ref{themainthm-IS}, Fubini's theorem, and a countable-union argument.
\end{proof}

We can also obtain quantitative bounds on the exceptional set of initial data for which we don't observe nice boundedness behavior. For example, the following is based on the fact that if we are sampling the initial data $\theta_i^0$ independently from a fixed distribution on $[-\pi,\pi]$, then by a simple Chernoff bound, the initial average influence $R_0$ will be not too far from its expected value.
\begin{theorem}\label{maincor}
	Assume we are given parameters $\Omega$ and $\kappa$, and $2\pi$-periodic Lipschitz interaction functions $S$ and $I$ that satisfy the constraints \eqref{c_1}, \eqref{c_2}, and \eqref{c_3}. For each initial data $\{\theta_i^0\}_{i=1}^N$, denote by $\{\theta_i(t)\}_{i=1}^N$ the solution to \eqref{GenWinfree}.
	
	Let $\mu$ be a probability measure on $[-\pi,\pi]$, and denote and assume
	\begin{equation}\label{mu-pos}
		R^*\coloneqq \int_{-\pi}^\pi I(\theta)d\mu(\theta)>0.
	\end{equation}
	Assume $\kappa$ is large enough so that
	\begin{equation}\label{cor-kappa-large}
		\kappa>\max\left\{\frac{4(4c_2)^{p/q}}{c_1c_3}\cdot\frac{\|\Omega\|_\infty}{(R^*)^{1+\frac pq}},\frac{4}{c_1c_3(\pi-\alpha_0)^p}\cdot \frac{\|\Omega\|_\infty}{R^*}\right\}.
	\end{equation}
	Then
	\begin{align*}
		&\mu^{\otimes N}\left\{\{\theta_i^0\}_{i=1}^N\in [-\pi,\pi]^N:R(t)> \frac{c_3 R^*}{4}~\forall t\ge 0,\sup_{t\ge 0} \theta_i(t)-\inf_{t\ge 0}\theta_i(t)<2\pi ~\forall i\in [N]\right\}\\
		&\ge 1-\exp\left(-\frac{(R^*)^2N}{2 \|I\|_{\sup}^2 }\right),
	\end{align*}
	where $\mu^{\otimes N}$ denotes the product measure on $[-\pi,\pi]^N$.
\end{theorem}

Under more assumptions, we can prove an improvement as $\kappa$ becomes large.
\begin{theorem}\label{maincor-kappalarge}
	Assume we are given parameters $\Omega$ and $\kappa$, and $2\pi$-periodic Lipschitz interaction functions $S$ and $I$ that satisfy the constraints \eqref{c_1}, \eqref{c_2}, and \eqref{c_3}. In addition, let $\mu$ be a probability measure on $[-\pi,\pi]$ under which the function $I$ satisfies\footnote{This is equivalent to requiring $\mu\{\theta\in [-\pi,\pi]:I(\theta)<\varepsilon\}\lesssim \varepsilon^\beta$, by Lemma \ref{lem:extreme-close} and the discussion preceding it. So it roughly means that when $\theta\sim\mu$, $I(\theta)$ is not too concentrated near $0$.}
	\begin{equation}\label{eq:I-moment}
		\int_{-\pi}^\pi e^{-\lambda I(\theta)}d\mu(\theta)\le \frac{C_\mu}{\lambda^\beta},\quad \lambda>0,
	\end{equation}
	for some $C_\mu,\beta>0$.
	For each initial data $\{\theta_i^0\}_{i=1}^N$, denote by $\{\theta_i(t)\}_{i=1}^N$ the solution to \eqref{GenWinfree}.

	Assume $\kappa$ is large enough so that
	\begin{equation}\label{eq:kappa-large-cor}
		\kappa>\max\left\{\frac{2(2c_2)^{p/q}}{c_1c_3}\left(\frac{e}{\beta}\right)^{1+\frac pq}C_\mu^{\frac 1\beta (1+\frac pq)}\|\Omega\|_\infty,\frac{2eC_\mu^{1/\beta}}{c_1c_3(\pi-\alpha_0)^p\beta} {\|\Omega\|_\infty}\right\}.
	\end{equation}
	Then
	\begin{align*}
		&\mu^{\otimes N}\Big\{\{\theta_i^0\}_{i=1}^N\in [-\pi,\pi]^N:\sup_{t\ge 0} \theta_i(t)-\inf_{t\ge 0}\theta_i(t)<2\pi ~\forall i\in [N]\Big\}\\
		&\ge 1-C_\mu^N\left(e/\beta\right)^{\beta N}\max\left\{\left(\frac{
			2}{c_1c_3}\frac{\|\Omega\|_\infty}{\kappa}\right)^{\frac{1}{1+p/q}}(2c_2)^{\frac{p/q}{1+p/q}},\frac{2}{c_1c_3(\pi-\alpha_0)^p}\frac{\|\Omega\|_\infty}{\kappa}\right\}^{\beta N},
	\end{align*}
	where $\mu^{\otimes N}$ denotes the product measure on $[-\pi,\pi]^N$.
\end{theorem}

With a further assumption on $I$, we can prove the following quantitative improvement in time. Here we denote by $m$ the normalized Lebesgue measure on $[-\pi,\pi]^N$ so that $m([-\pi,\pi]^N)=1$.
\begin{theorem}\label{maincor-quant}
	Assume we are given parameters $\Omega$ and $\kappa$ and $2\pi$-periodic Lipschitz interaction functions $S$ and $I$ that satisfy the constraints \eqref{c_1}, \eqref{c_2}, \eqref{c_3}, \eqref{c_4}, \eqref{c_5}, and the following strengthening of \eqref{c_6}: for some $r\ge 1$ and $c_5>0$,
	\begin{equation}\label{c_7}
		I(\theta)\ge c_5 (\pi-|\theta|)^r \mbox{ for }  \theta\in [-\pi,\pi],
	\end{equation}
	For each initial data $\{\theta_i^0\}_{i=1}^N$, denote by $\{\theta_i(t)\}_{i=1}^N$ the solution to \eqref{GenWinfree}.

	If $\kappa$ is large enough so that
	\begin{equation}\label{eq:kappa-large-maincor-quant}
		\kappa>\max\left\{\frac{4(4c_2)^{p/q}}{c_1c_3}\cdot\frac{\|\Omega\|_\infty}{{I_*}^{1+\frac pq}},\frac{4}{c_1c_3(\pi-\alpha_0)^p}\cdot \frac{\|\Omega\|_\infty}{{I_*}}\right\},
	\end{equation}
	then, for every $T\ge 0$,
	\begin{align*}
		&m\left\{\Theta^0\in [-\pi,\pi]^N:R(t)> \frac{c_3I_*}{4}~\forall t\ge T \mbox{ and }\max_{i\in [N]}\left(\sup_{t\ge T} \theta_i(t)-\inf_{t\ge T}\theta_i(t)\right)<2\pi \right\}\\
		&\ge 1-\left(\exp\left(\frac{rI_*^2}{2\|I\|^2_{\sup}}\right)+\frac{c_4c_5\pi^r r^{r}}{2e\Gamma(1/r)^r(1+r/N)}\kappa  I_*T\right)^{-N/r}.
	\end{align*}
	
Moreover, for every $T\ge 0$ we have\footnote{If $\Omega=0$ so that the expression is undefined, the measure is $1$.}
\[
		m\Bigl\{\Theta^0\in[-\pi,\pi]^N:\ \sup_{t\ge T}\theta_i(t)-\inf_{t\ge T}\theta_i(t)<2\pi\ \ \forall i\in[N]\Bigr\}
		\ge 1-A_r^N\Bigl(K(\kappa)+\frac{c_4 r I_*}{2(1+r/N)}\,\kappa T\Bigr)^{-N/r},
\]
	where
	\begin{align*}
		A_r&\coloneqq\frac{e^{1/r}\,\Gamma(1/r)}{c_5^{1/r}\,\pi\, r^{1-1/r}},\\
		K(\kappa)&\coloneqq\min\left\{\left(\frac{c_1c_3}{2(2c_2)^{p/q}}\cdot\frac{\kappa}{\|\Omega\|_\infty}\right)^{\frac{q}{p+q}},\ \frac{c_1c_3(\pi-\alpha_0)^p}{2}\cdot\frac{\kappa}{\|\Omega\|_\infty}\right\}.
	\end{align*}
\end{theorem}

As a by-product of the proof of Theorem \ref{mainthm}, we will deduce statements about the behavior of subpopulations. For $\emptyset\neq \mathcal{B}\subseteq [N]$ denote
\[
\Omega_\mathcal{B}\coloneqq (\omega_i)_{i\in \mathcal{B}},\quad \Theta_\mathcal{B}\coloneqq (\theta_i)_{i\in \mathcal{B}},\quad 
\|\Omega_\mathcal{B}\|_\infty\coloneqq \max_{i\in \mathcal{B}} |\omega_i|,\quad \|\Theta_\mathcal{B}\|_\infty\coloneqq \max_{i\in \mathcal{B}} |\theta_i|.
\]

\begin{definition}
	Let $\Theta$ be a solution to \eqref{GenWinfree}. 
	For $\mathcal{B}\subseteq [N]$, we say that the ensemble $\Theta$ exhibits $\mathcal{B}$-\emph{partial oscillator death} if the subensemble $\Theta_\mathcal{B}$ is bounded:
	\[
	\sup_{t\ge 0}\|\Theta_\mathcal{B}(t)\|_\infty<\infty.
	\]
	
\end{definition}

We present our result on partial oscillator death as follows.

\begin{proposition}[Criterion for partial oscillator death in \eqref{GenWinfree}]\label{general-pod}
	Let $\Theta(t)$ be the solution to \eqref{GenWinfree} with parameters $\{\omega_i\}_{i=1}^N$, $\kappa$, and initial data $\{\theta_i^0\}_{i=1}^N$, and let the $2\pi$-periodic Lipschitz functions $I$ and $S$ satisfy \eqref{c_1}, \eqref{c_2}, and \eqref{c_3}. Suppose $0<\rho\le \|I\|_{\mathrm{sup}}$ and $\emptyset\neq \mathcal{A}\subseteq \mathcal{B}\subseteq  [N]$ satisfy
	\begin{equation}\label{pod-cond}
		\frac 1N \sum_{i\in \mathcal{A}}I(\theta_i^0)> \frac{\rho}{c_3},\quad \kappa>\frac{\|\Omega_\mathcal{B}\|_\infty}{\rho c_1(\pi-\alpha_0)^p}
	\end{equation}
	and
	\begin{equation}\label{pod-cond-2}
		\theta_i^0\in \left[-\pi+\left(\frac{{\|\Omega_\mathcal{B}\|_\infty}}{\kappa \rho c_1}\right)^{1/p},\pi-\left(\frac{{\|\Omega_\mathcal{B}\|_\infty}}{\kappa \rho c_1}\right)^{1/p}\right],\quad \forall i \in \mathcal{A}.
	\end{equation}
	Then
	\begin{enumerate}[(a)]
		\item $R(t)> \rho$  for $t\in [0,\infty)$,
		\item $\theta_i(t)\in [-\pi+\left(\frac{{\|\Omega_\mathcal{B}\|_\infty}}{\kappa \rho c_1}\right)^{1/p},\pi-\left(\frac{{\|\Omega_\mathcal{B}\|_\infty}}{\kappa \rho c_1}\right)^{1/p}]$ for $i\in \mathcal{A}$ and $t\ge 0$,
		\item $\sup_{t\ge 0} \theta_i(t)-\inf_{t\ge 0}\theta_i(t)<2\pi$ for $i\in \mathcal{B}$.
	\end{enumerate}
\end{proposition}

For the influence function $I_n(\theta)=a_n(1+\cos\theta)^n$ with $S=-\sin$, Ko, Ha, and Yoon obtained partial death when a sufficiently large subensemble initially lies in a prescribed arc \cite[Theorem~4.2]{ko2023emerging}. They also discussed the case where roughly half the population initially lies in $(-\pi/2,\pi/2)$ \cite[Remark~4.4]{ko2023emerging}. 
%%%%%%%%%%%%%%%%%%%%%%%%%%%%%

\section{Order parameter bootstrapping}
%%%%%%%%%%%%%%%%%%%%%%%%%%%%%%%%%%%%%%

The purpose of this section is to prove Theorem \ref{mainthm} and Proposition \ref{general-pod}. In subsection \ref{subsec:toy}, we first prove toy versions of Theorem \ref{mainthm}, which tell us why it is important to have a uniform-in-time lower bound on the order parameter when proving oscillator death. Then, in subsection \ref{subsec:mainthm}, we prove Theorem \ref{mainthm} itself by this bootstrapping method, along which we will prove the criterion for partial oscillator death, namely Proposition \ref{general-pod}.

\subsection{Two toy models}\label{subsec:toy}
We temporarily set aside \eqref{c_1}-\eqref{c_3}.
In the case where $I$ is everywhere strictly positive and $S$ changes sign at least once, it will be straightforward to rigorously prove the oscillator death phenomenon for all initial data with a uniformly bounded $\kappa$; see Proposition \ref{trivial} below, which will serve as a toy model for our bootstrapping proof method in subsection \ref{subsec:toy}.
\subsubsection{Each oscillator constrains itself}
Suppose
\begin{equation}\label{eq:toy-0}
	I\ge 0,\quad \min_{\theta\in [-\pi,\pi]}I(\theta)S(\theta)<0<\max_{\theta\in [-\pi,\pi]}I(\theta)S(\theta).
\end{equation}
In the single oscillator case $N=1$ the ODE becomes
\[
\dot\theta_1=\omega_1+\kappa I(\theta_1)S(\theta_1)
\]
and it is easy to see that $\kappa>\frac{|\omega_1|}{\min\{-\min IS, \max IS\}}$ implies boundedness of $\theta_1$. It is not hard to extend this argument to higher $N$ if we are willing to pay the price of a $\kappa$ proportional to $N$.
\begin{proposition}[Criterion for partial oscillator death under \eqref{eq:toy-0}]\label{verytrivial}
	Let $\Theta=\Theta(t)$ be the solution to \eqref{GenWinfree} with parameters $\{\omega_i\}_{i=1}^N$, $\kappa$, and initial data $\{\theta_i^0\}_{i=1}^N$, and with the $2\pi$-periodic Lipschitz interaction functions $I$ and $S$ satisfying \eqref{eq:toy-0}.
	
	Fix $\mathcal{B}\subset [N]$. If
	\begin{equation}\label{kappa-N-trivial}
		\kappa>\frac{N\|\Omega_\mathcal{B}\|_\infty}{\min\{-\min IS,\max IS\}},
	\end{equation}
	then
	\[
	\sup_{t\ge 0} \theta_i(t)-\inf_{t\ge 0}\theta_i(t)<2\pi \quad \forall i\in\mathcal{B}.
	\]
	
\end{proposition}
\begin{proof}
	Let $\alpha_0,\beta_0\in [-\pi,\pi]$ such that
	\[
	\alpha_0\in\arg\min IS, \quad \beta_0\in \arg\max IS,
	\]
	so that $(IS)(\alpha_0)<0$ and $(IS)(\beta_0)>0$. In particular, $I(\alpha_0)>0$, $S(\alpha_0)<0$, $I(\beta_0)>0$, and $S(\beta_0)>0$. For any $i\in \mathcal{B}$ we see by \eqref{kappa-N-trivial} that $\theta_i(t_0)\equiv\alpha_0 \mod 2\pi$ implies
	\begin{equation}\label{waste}
		\dot\theta_i(t_0)=\omega_i+\frac{\kappa}{N}(IS)(\alpha_0)+\frac{\kappa}{N}\sum_{j\neq i}I(\theta_j(t_0))S(\alpha_0)\le \omega_i+\frac{\kappa}{N}(IS)(\alpha_0)\stackrel{\mathclap{\eqref{kappa-N-trivial}}}{<}0,
	\end{equation}
	and similarly that $\theta_i(t_0)\equiv\beta_0 \mod 2\pi$ implies $\dot\theta_i(t_0)>0$. Choose lifts $b$ of $\beta_0$ and $a$ of $\alpha_0$ with $b<a<b+2\pi$. Each interval $[b+2k\pi,a+2k\pi]$ is forward invariant. If the initial phase lies in one of them, its range is at most $a-b<2\pi$. Otherwise it lies in a complementary interval $(a+2k\pi,b+2(k+1)\pi)$. If it never leaves that interval, its range is again less than $2\pi$. If it first exits through the left endpoint, the preceding finite trajectory segment has maximum strictly below $b+2(k+1)\pi$, and the subsequent trajectory stays in $[b+2k\pi,a+2k\pi]$. Its total range is therefore strictly less than $2\pi$. Exit through the right endpoint is treated symmetrically.
\end{proof}
In particular, Proposition \ref{verytrivial} tells us that the pathwise critical coupling strength is finite everywhere:
\[
\kappa_{\mathrm{pc}}(\Theta^0,\Omega,I,S)\le \frac{N\|\Omega\|_\infty}{\min\{-\min IS,\max IS\}}.
\]
However, this is not an effective bound for large $N$.

\subsubsection{Importance of a lower bound on the average influence}
Note that in \eqref{waste} we have wasted many nonpositive terms. The main idea of the bootstrapping argument for Theorem \ref{mainthm} is to guarantee a uniform-in-time lower bound on the average influence $R$. To see why we need such a condition, we examine the case when the interaction functions $I$ and $S$ satisfy the following:
\begin{equation}\label{eq:toy-I}
	I(\theta)\ge \rho\quad  \forall \theta\in [-\pi,\pi]
\end{equation}
for some $\rho>0$ and
\begin{equation}\label{eq:toy-S}
	\min_{\theta\in [-\pi, \pi]}S(\theta)<0<\max_{\theta\in [-\pi, \pi]}S(\theta).
\end{equation}

\begin{proposition}[Criterion for partial oscillator death under \eqref{eq:toy-I}-\eqref{eq:toy-S}]\label{trivial}
	Let $\Theta=\Theta(t)$ be the solution to \eqref{GenWinfree} with parameters $\{\omega_i\}_{i=1}^N$, $\kappa$, and initial data $\{\theta_i^0\}_{i=1}^N$, and with the $2\pi$-periodic Lipschitz interaction functions $I$ and $S$ satisfying \eqref{eq:toy-I} and \eqref{eq:toy-S}.
	
	Fix $\mathcal{B}\subset [N]$. If
	\begin{equation}\label{kappa-trivial}
		\kappa>\frac{\|\Omega_\mathcal{B}\|_\infty}{\rho \min\{-\min S,\max S\}},
	\end{equation}
	then
	\[
	\sup_{t\ge 0} \theta_i(t)-\inf_{t\ge 0} \theta_i(t)<2\pi \quad \forall i\in\mathcal{B}.
	\]
	
\end{proposition}
\begin{proof}
	Let $\alpha_0,\beta_0\in [-\pi,\pi]$ be such that
	\[
	\alpha_0\in\arg\min S, \quad \beta_0\in \arg\max S,
	\]
	so that $S(\alpha_0)<0$ and $S(\beta_0)>0$. For any $i\in \mathcal{B}$ we see by \eqref{GenWinfree_orderparam} and \eqref{kappa-trivial} (and the observation that $R\ge \rho $) that $\theta_i(t_0)\equiv\alpha_0 \mod 2\pi$ implies $\dot\theta_i(t_0)<0$ and that $\theta_i(t_0)\equiv\beta_0 \mod 2\pi$ implies $\dot\theta_i(t_0)>0$. The Proposition follows as in the invariant-interval argument of Proposition \ref{verytrivial}.
\end{proof}

Therefore, for $I$ and $S$ satisfying \eqref{eq:toy-I} and \eqref{eq:toy-S}, complete oscillator death happens for any initial data whenever $\kappa$ exceeds the fixed value given in \eqref{kappa-trivial} with $\mathcal{B}=[N]$:
\[
\kappa>\frac{\|\Omega\|_\infty}{\rho \min\{-\min S,\max S\}}.
\]
In other words, the pathwise critical coupling strength (recall Definition \ref{def:crit-IS}) is uniformly bounded as follows:
\[
\kappa_{\mathrm{pc}}(\Theta^0,\Omega,I,S)\le \frac{\|\Omega\|_\infty}{\rho \min\{-\min S,\max S\}}.
\]
Moreover, by choosing different $\mathcal{B}$, we obtain various sufficient coupling strengths for partial oscillator death. We have a full proof of the existence of the oscillator death regime (and partial oscillator death regime) in this case.

The rest of this section is an imitation of this ideal case. We will find conditions that serve as a proxy for \eqref{eq:toy-I} and thus guarantee oscillator death. The price for assuming these conditions will ultimately be paid either in the form of a large coupling strength depending on the initial data as in Theorem \ref{mainthm}, or by sacrificing a certain singular set of initial data (which, to our advantage, turns out to have asymptotically small measure) as in Theorems \ref{maincor}, \ref{themainthm-IS}, \ref{maincor-kappalarge}, and \ref{maincor-quant}.

\subsection{The main setting}\label{subsec:mainthm}

The purpose of this subsection is to prove Theorem \ref{mainthm} and Proposition \ref{general-pod}.

Recall our assumptions \eqref{c_1}-\eqref{c_3} on $S$ and $I$: for some $\alpha_0\in (0,\pi)$ we have
\begin{equation*}\tag{\ref{c_1}}
	S(\theta)\le -c_1 (\pi-\theta)^p \mbox{ for }  \theta\in [\alpha_0,\pi],\quad S(\theta)\ge c_1 (\theta+\pi)^p \mbox{ for }  \theta\in [-\pi,-\alpha_0],
\end{equation*}
\begin{equation*}\tag{\ref{c_2}}
	0\le I(\theta)\le c_2 (\pi-|\theta|)^q \mbox{ for }  \theta\in [-\pi,\pi],
\end{equation*}
\begin{equation*}\tag{\ref{c_3}}
	\min_{|\phi|\le \max\{|\theta|,\alpha_0\}}I(\phi)\ge c_3 I(\theta),\mbox{ for }\theta\in [-\pi, \pi].
\end{equation*}

The starting point of the analysis is the observation that, if we make the a priori assumption that the order parameter $R(t)$ is uniformly bounded below in time, then we have some control on the behavior of some of the variables.
\begin{lemma}[A priori estimate]\label{gen-a-priori}
	Let $\Theta=\Theta(t)$ be the solution to \eqref{GenWinfree} with parameters $\{\omega_i\}_{i=1}^N$, $\kappa$, and initial data $\{\theta_i^0\}_{i=1}^N$, and let $I$ and $S$ satisfy \eqref{c_1}, \eqref{c_2}, and \eqref{c_3}. Suppose $T>0$, $0<\rho \le \|I\|_{\sup}$, and $\mathcal{B}\subset [N]$ satisfy
	\[
	R(t)\ge \rho, ~\forall t\in [0,T), \quad and\quad \kappa>\frac{{\|\Omega_\mathcal{B}\|_\infty}}{\rho c_1 (\pi-\alpha_0)^p}.
	\]
	Let $i\in \mathcal{B}$ be such that $\theta_i^0\in \left[-\pi+\left(\frac{{\|\Omega_\mathcal{B}\|_\infty}}{\kappa \rho c_1}\right)^{1/p},\pi-\left(\frac{{\|\Omega_\mathcal{B}\|_\infty}}{\kappa \rho c_1}\right)^{1/p}\right]$. Then $|\theta_i(t)|\le\max\{ |\theta_i^0|,\alpha_0\}$ and $I(\theta_i(t))\ge c_3 I(\theta_i^0)$ for $t\in [0,T)$.
\end{lemma}
\begin{proof}
	We compute that for any $t_0\in [0,T)$, if $\theta_i(t_0)\in \left[\alpha_0,\pi-\left(\frac{{\|\Omega_\mathcal{B}\|_\infty}}{\kappa \rho c_1}\right)^{1/p}\right]$ (note that our choice of $\kappa$ makes this a nonempty interval) then
	\[
	\dot{\theta}_i(t_0)=\omega_i+\kappa R(t_0)S(\theta_i(t_0))\stackrel{\eqref{c_1}}{\le} {\|\Omega_\mathcal{B}\|_\infty}-\kappa \rho c_1 (\pi-\theta_i(t_0))^p \le 0,
	\]
	and similarly if $\theta_i(t_0)\in \left[-\pi+\left(\frac{{\|\Omega_\mathcal{B}\|_\infty}}{\kappa \rho c_1}\right)^{1/p},-\alpha_0\right]$ then $\dot{\theta}_i(t_0)\ge 0$. By a standard exit-time argument, we have $|\theta_i(t)|\le\max\{ |\theta_i^0|,\alpha_0\}$ for $t\in [0,T)$. This then implies $I(\theta_i(t))\ge c_3 I(\theta_i^0)$ by \eqref{c_3}.
\end{proof}

All in all, Lemma \ref{gen-a-priori} says that if we have an a priori uniform-in-time lower bound for the average influence $R=\frac 1N\sum_{j=1}^N I(\theta_j)$, then for those $\theta_i$ that are far from $\pi$ (modulo $2\pi$) we have a lower bound on $I(\theta_i)$. If we can find a large enough number of such $\theta_i$'s, we would be able to deduce a lower bound on their average $R$. The main idea of our proof of Theorem \ref{mainthm} is to formalize this into a bootstrapping argument so as to guarantee a lower bound on $R(t)$ for all $t\ge 0$.

\begin{proof}[Proof of Proposition \ref{general-pod}]
	Define
	\[
	\mathcal{T}\coloneqq \{T>0: R(t)> \rho \mbox{ for }t\in [0,T)\}.
	\]
	Noting from $c_3\le 1$ and \eqref{pod-cond}-(i) that 
	\[
	{R(0)}\ge \frac 1N \sum_{i\in \mathcal{A}}I(\theta_i^0)> \frac{\rho}{c_3}\ge\rho,
	\]
	by continuity of $R(t)$ we may find a small $\delta>0$ such that $R(t)>\rho $ for $t\in [0,\delta)$. It then follows that $\delta\in \mathcal{T}$, so $T^*\coloneqq \sup \mathcal{T}>0$. It is immediate that $\mathcal{T}\supset(0,T^*)$. 
	
	Now by \eqref{pod-cond} and \eqref{pod-cond-2}, Lemma \ref{gen-a-priori} applies up to time $T^*$, so  we have $I(\theta_i(t))\ge c_3 I(\theta_i^0)$ for all $i\in \mathcal{A}$ and all $t\in [0,T^*)$, which gives
	\[
	R(t)\ge \frac 1N\sum_{i\in \mathcal{A}}I(\theta_i(t))\ge c_3 \cdot \frac 1N\sum_{i\in \mathcal{A}}I(\theta_i^0),\quad t\in [0,T^*).
	\]
	If we had $T^*<\infty$, then by continuity of $R$ we would have
	\[
	R(T^*)\ge  c_3 \cdot \frac 1N\sum_{i\in \mathcal{A}}I(\theta_i^0)\stackrel{\eqref{pod-cond}-(\mathrm{i})}{>}\rho,
	\]
	and again by continuity of $R$ there would exist a $\delta>0$ such that $R(t)>\rho$ for $t\in [T^*,T^*+\delta)$, contradicting the definition of $T^*$. Thus, we must have $T^*=\infty$, i.e., $R(t)> \rho$ for all $t\ge 0$. This is assertion (a) of Proposition \ref{general-pod}.
	
	Since Lemma \ref{gen-a-priori} applies up to time $T^*=\infty$, we have assertion (b) of Proposition \ref{general-pod}.
	
	For (c), fix $i\in\mathcal B$. By (a), \eqref{c_1}, and \eqref{pod-cond}, whenever $\theta_i(t)=\alpha_0+2k\pi$ for some $k\in\mathbb Z$ we have
		\[
		\dot\theta_i(t)\le\|\Omega_{\mathcal B}\|_\infty-\kappa\rho c_1(\pi-\alpha_0)^p<0.
		\]
		Similarly, $\dot\theta_i(t)>0$ whenever $\theta_i(t)=-\alpha_0+2k\pi$. The invariant-interval argument in the proof of Proposition~\ref{verytrivial}, with $b=-\alpha_0$ and $a=\alpha_0$, gives
		$\sup_{t\ge0}\theta_i(t)-\inf_{t\ge0}\theta_i(t)<2\pi$.
\end{proof}

We are now ready to prove Theorem \ref{mainthm}. We will apply our criterion for partial oscillator death given in Proposition \ref{general-pod}. By choosing the coupling strength $\kappa$ to be sufficiently large depending on the initial data, we will be able to find a subensemble $\mathcal{A}$ which satisfies the conditions \eqref{pod-cond}-(i) and \eqref{pod-cond-2}.

\begin{proof}[Proof of Theorem \ref{mainthm}]
	After modulo $2\pi$ shifts, we may assume that $\theta_i^0\in [-\pi,\pi)$ for all $i\in [N]$. Define
	\[
	\mathcal{A}=\{i\in [N]:I(\theta_i^0)\ge \frac{{R_0}}{2} \}.
	\]
	Then
	\begin{equation}\label{gen_lb}
		\frac 1N\sum_{i\in \mathcal{A}}I(\theta_i^0)\stackrel{\eqref{gen_order_parameter}}{=}{R_0}-\frac 1N\sum_{i\in [N]\setminus \mathcal{A}}I(\theta_i^0)>{R_0}-\frac{{R_0}}{2}=\frac{{R_0}}{2}.
	\end{equation}
	We can also see by \eqref{c_2} that 
	\begin{equation}\label{gen_range}
		|\theta_i^0|\le \pi-\left(\frac{{R_0}}{2c_2}\right)^{1/q}\stackrel{\eqref{gen_large_kappa}-(\mathrm{i})}{\le} \pi -\left(\frac{{\|\Omega\|_\infty}}{\kappa \cdot \frac{c_3 R_0}{2}\cdot c_1}\right)^{1/p},\quad \forall i\in \mathcal{A}.
	\end{equation}
	
	We may now see that \eqref{gen_lb} and \eqref{gen_range} satisfy the hypotheses of Proposition \ref{general-pod} with $\rho=\frac{c_3 R_0}{2}$ and $\mathcal{B}=[N]$, with \eqref{gen_large_kappa}-(ii) becoming \eqref{pod-cond}-(ii). Now Proposition \ref{general-pod} (a,c) give statements (a) and (b).
\end{proof}

%%%%%%%%%%

%%%%%%%%%%%%%%%%%%%%%%%%%%%%%%%%%%%%%%%%%%%%%%%%%%%%%%%%%%%%%%%%%%%
\section{Volumetric arguments}\label{sec:large_deviations}
The purpose of this section is to prove Theorems \ref{maincor}, \ref{maincor-kappalarge}, \ref{themainthm-IS}, and \ref{maincor-quant}. First, in subsection \ref{subsec:large_deviations}, we will recall some basic large deviations theory to provide estimates on the volume of certain singular sets and then derive Theorems \ref{maincor} and \ref{maincor-kappalarge} from Theorem \ref{mainthm}. Then, in subsection \ref{subsec:instability}, we will use the divergence to examine the evolution of the volume of the singular sets, to prove Theorems \ref{themainthm-IS} and \ref{maincor-quant} from Theorem \ref{mainthm}.
%%%%%%%%%%%%%%%%%%%%%%%%%%%%%%%%%%%%%%
\subsection{Some large deviations theory}\label{subsec:large_deviations}

We apply basic large deviation tools to prove Theorems \ref{maincor} and \ref{maincor-kappalarge}.

In this paragraph, we recall standard results and notations in large deviations theory \cite[Section 3.1]{van2014probability}. For a given $\sigma>0$, a real-valued random variable $X$ is said to be $\sigma^2$-\textit{subgaussian} if $X$ is integrable and
\[
\mathbb{E}[\exp(\lambda(X-\mathbb{E}X))]\le \exp\left(\frac{\lambda^2 \sigma^2}{2}\right),\quad \forall \lambda\in \mathbb{R}.
\]
If the independent random variables $X$ and $Y$ are $\sigma^2$- and $\tau^2$-subgaussian, respectively, then $X+Y$ is $(\sigma^2+\tau^2)$-subgaussian. The Chernoff bound states that if $X$ is $\sigma^2$-subgaussian, then
\begin{equation}\label{Chernoff}
	\mathbb{P}[X\ge\mathbb{E}X+ t],\mathbb{P}[X\le \mathbb{E}X- t]\le \exp\left(-\frac{t^2}{2\sigma^2}\right),\quad \forall  t>0.
\end{equation}
Thus, if $X_1,\cdots,X_n$ are independent $\sigma^2$-subgaussian random variables, then $\frac{\sum_{i=1}^n X_i}{n}$ is $\sigma^2/n$-subgaussian so that for $t>0$,
\[
\mathbb{P}\left[ \frac{\sum_{i=1}^n X_i}{n}\ge\frac{\sum_{i=1}^n\mathbb{E}X_i}{n}+ t\right],\mathbb{P}\left[\frac{\sum_{i=1}^nX_i}{n}\le\frac{\sum_{i=1}^n\mathbb{E}X_i}{n}- t\right]\le \exp\left(-\frac{nt^2}{2\sigma^2}\right).
\]

We also need an estimate near the upper endpoint of a distribution. Suppose $X\le M$ almost surely and $\mathbb{P}[X\ge M-s]\le Ds^\alpha$ for all $s>0$, where $D,\alpha>0$. For $\lambda>0$, Tonelli's theorem gives
\[
e^{-\lambda M}\mathbb{E}e^{\lambda X}= \lambda \int_0^\infty e^{-\lambda s}\mathbb{P}[X\ge M-s]ds\le D \Gamma(1+\alpha)\lambda^{-\alpha}.
\]
The converse estimate is as follows.
\begin{lemma}[{\cite[Lemma 28]{ryoo2026almost}}]\label{lem:extreme-close}
	Let $X$ be a random variable such that for some constants $C,\alpha>0$, we have $\mathbb{E}e^{\lambda X}\le \frac{C}{\lambda^\alpha}e^{\lambda M}$ for all $\lambda>0$. Then
	\[
	\mathbb{P}[X\ge M-\varepsilon]\le C\left(\frac{e\varepsilon}{\alpha}\right)^\alpha,\quad \varepsilon>0.
	\]
	Furthermore, if $X_1,\cdots,X_N$ are i.i.d.~copies of $X$, where $N\in \mathbb{N}$, then
	\[
	\mathbb{P}\left[\frac{X_1+\cdots+X_N}{N}\ge M-\varepsilon\right]\le \left(C\left(\frac{e\varepsilon}{\alpha}\right)^\alpha\right)^N.
	\]
\end{lemma}

\begin{proof}[Proof of Theorem \ref{maincor}]
	The distribution $\mu^{\otimes N}$ means that we are independently and identically sampling $\theta_i^0\sim \mu$, so ${R_0}=\frac 1N\sum_{j=1}^N I(\theta_j^0)$ is the sum of the independent random variables $\frac 1N I(\theta_j^0)$, $j=1,\cdots, N$. By the Hoeffding lemma (which states that if $X$ is a real-valued random variable with $a\le X\le b$ almost surely for some $a,b\in \mathbb{R}$, then $X$ is $(b-a)^2/4$-subgaussian), $\frac 1N I(\theta_j^0)$ is $\frac{\|I\|_{\sup}^2}{4N^2}$-subgaussian, so by independence, ${R_0}=\sum_{j=1}^N \frac 1N I(\theta_j^0)$ is $\frac{\|I\|_{\sup}^2}{4N}$-subgaussian. As $\mathbb{E}_{\mu^{\otimes N}}{R_0}=R^*$, we conclude
	
	\begin{align*}
		&\mu^{\otimes N}\left\{\{\theta_i^0\}_{i=1}^N\in [-\pi,\pi]^N:
		\begin{array}{l}
			\Theta(t)\mbox{ satisfies }R(t)> \frac{c_3 R^*}{4}~\forall t\ge 0 \\
			\mbox{ and }\sup_{t\ge 0} \theta_i(t)-\inf_{t\ge 0}\theta_i(t)<2\pi ~\forall i\in [N]
		\end{array}\right\}\\
		&\stackrel{\mathclap{\mathrm{Theorem~} \ref{mainthm},\eqref{cor-kappa-large}}}{\ge}\qquad\qquad \mu^{\otimes N}\Big\{\{\theta_i^0\}_{i=1}^N\in [-\pi,\pi]^N:{R_0}>\frac{R^*}2\Big\}\\
		&=1-\mu^{\otimes N}\left\{\{\theta_i^0\}_{i=1}^N\in [-\pi,\pi]^N:{R_0}\le R^*-\frac{R^*}2\right\}\\
		&\stackrel{\eqref{Chernoff}}{\ge} 1-\exp\left(-\frac{(R^*/2)^2}{2\cdot \|I\|_{\sup}^2 /4N}\right)=1-\exp\left(-\frac{(R^*)^2N}{2 \|I\|_{\sup}^2 }\right).
	\end{align*}
\end{proof}

\begin{proof}[Proof of Theorem \ref{maincor-kappalarge}]
	The distribution $\mu^{\otimes N}$ means that we are independently and identically sampling $\theta_i^0\sim \mu$, so ${R_0}=\frac 1N\sum_{j=1}^N I(\theta_j^0)$ is the sum of the independent random variables $\frac 1N I(\theta_j^0)$, $j=1,\cdots, N$. By \eqref{eq:I-moment} and Lemma \ref{lem:extreme-close} with $M=0$, we have that
	\begin{equation}\label{eq:F-1}
		\mu^{\otimes N}\left\{\{\theta_i^0\}_{i=1}^N\in [-\pi,\pi]^N:{R_0}=\frac 1N\sum_{j=1}^NI(\theta_j^0) \le \varepsilon\right\}\le \left(C_\mu\left(\frac{e\varepsilon}{\beta}\right)^\beta\right)^N.
	\end{equation}
	By condition \eqref{eq:kappa-large-cor}, we may find $\varepsilon>0$ such that $C_\mu\left(\frac{e\varepsilon}{\beta}\right)^\beta<1$,
	\begin{equation}\label{eq:F-2}
		\varepsilon>\max\left\{\left(\frac{
			2}{c_1c_3}\frac{\|\Omega\|_\infty}{\kappa}\right)^{\frac{1}{1+p/q}}(2c_2)^{\frac{p/q}{1+p/q}},\frac{2}{c_1c_3(\pi-\alpha_0)^p}\frac{\|\Omega\|_\infty}{\kappa}\right\}
	\end{equation}
	and
	\[
	\kappa>\max\left\{\frac{2(2c_2)^{p/q}}{c_1c_3}\cdot\frac{\|\Omega\|_\infty}{{\varepsilon}^{1+\frac pq}},\frac{2}{c_1c_3(\pi-\alpha_0)^p}\cdot \frac{\|\Omega\|_\infty}{{\varepsilon}}\right\}.
	\]
	By Theorem \ref{mainthm}, we have
	\begin{align*}
		&\mu^{\otimes N}\Big\{\{\theta_i^0\}_{i=1}^N\in [-\pi,\pi]^N:\sup_{t\ge 0} \theta_i(t)-\inf_{t\ge 0}\theta_i(t)<2\pi ~\forall i\in [N]\Big\}\\
		&\ge \mu^{\otimes N}\left\{\{\theta_i^0\}_{i=1}^N\in [-\pi,\pi]^N:{R_0}=\frac 1N\sum_{j=1}^NI(\theta_j^0)> \varepsilon\right\}\\
		&\ge 1-\mu^{\otimes N}\left\{\{\theta_i^0\}_{i=1}^N\in [-\pi,\pi]^N:{R_0}=\frac 1N\sum_{j=1}^NI(\theta_j^0)\le \varepsilon\right\}.
	\end{align*}
	Combining this inequality with \eqref{eq:F-1} and then letting $\varepsilon$ decrease to the right-hand side of \eqref{eq:F-2} gives the stated result. Hypothesis \eqref{eq:kappa-large-cor} ensures that the required choices of $\varepsilon$ exist.
\end{proof}

%%%%%%%%%%%%%%%%%%%%%%%%%%%%%%%%%%%%%
\subsection{Instability of states with small order parameter}\label{subsec:instability}
In this subsection, we prove Theorems \ref{themainthm-IS} and \ref{maincor-quant}. We will control the volume of a singular set using the divergence of the flow \eqref{GenWinfree}; the argument of this section is inspired by Section 6 of \cite{ha2020asymptotic}.
Note that the Winfree model \eqref{GenWinfree} gives the integral curves to the following vector field:
\begin{equation}\label{vf-1-IS}
	F^{I,S}: \mathbb{T}^N\rightarrow T\mathbb{T}^N,\quad F^{I,S}=(F^{I,S}_1,\cdots,F^{I,S}_N),
\end{equation}
where
\begin{equation}\label{vf-2-IS}
	F^{I,S}_i(\Theta)=\omega_i+\frac{\kappa}{N}\sum_{j=1}^{N} I(\theta_j)S(\theta_i).
\end{equation}
Denote the flow of this vector field by $\Phi^{I,S}_t$. Since $I,S$ are Lipschitz, $F^{I,S}$ is Lipschitz and its flow maps are bi-Lipschitz for every finite time. Derivatives below are interpreted almost everywhere. The almost-everywhere Jacobian satisfies Liouville's identity
\[
\det D\Phi_t^{I,S}(x)=
\exp\left(\int_0^t(\nabla\cdot F^{I,S})(\Phi_s^{I,S}(x))\,ds\right)
\quad\text{for a.e. }x.
\]
Together with the area formula, this implies that, for every measurable set $E$, the function $t\mapsto m(\Phi_t^{I,S}(E))$ is locally absolutely continuous and its derivative equals
$\int_{\Phi_t^{I,S}(E)}\nabla\cdot F^{I,S}\,dm$ for a.e. $t$. Thus the volume differential inequalities used below remain valid at Lipschitz regularity.
The divergence satisfies, under the assumptions \eqref{c_4}, \eqref{c_5}, and $I\ge 0$,
\begin{equation}\label{div-IS}
	\nabla \cdot F^{I,S}=\sum_{i=1}^{N} \frac{\partial F^{I,S}_i}{\partial \theta_i}=\frac{\kappa}{N}\sum_{i, j=1,\cdots, N} I(\theta_j)S'(\theta_i)+\frac{\kappa}{N}\sum_{i=1}^NI'(\theta_i)S(\theta_i)\ge c_4\kappa N R(I_*-R).
\end{equation}
Again, the right-hand side is independent of the choice of natural frequencies $\omega_i$, and depends only on $\kappa$, $N$ and $R$. 

\begin{proposition}\label{nodispersed-IS-qual}
	Consider the Winfree model \eqref{GenWinfree} with interaction functions $I$ and $S$ satisfying \eqref{c_4}, \eqref{c_5}, and \eqref{c_6}. Let $\kappa>0$, $N$, and $\Omega=(\omega_1,\cdots,\omega_N)$ be fixed, and consider the flow $\Phi_t^{I,S}$ generated by \eqref{vf-1-IS}-\eqref{vf-2-IS}. Then, for any $0<\delta<I_*$,  the Borel set
	\[
	U_{I_*-\delta}^{\infty,I,S}=\{ \Theta^0\in \bbt^N: R(\Phi_t^{I,S}(\Theta^0))<I_*-\delta\mbox{ for all } t\ge 0\}
	\]
	has measure zero.
\end{proposition}
\begin{proof}
For finite $T\ge0$ and $\eta>0$, the set
		\[
		U_\eta^{T,I,S}=\{\Theta^0\in\bbt^N:\max_{0\le t\le T} R(\Phi_t^{I,S}(\Theta^0))<\eta\}
		\]
		is open by continuity. Hence $U_{I_*-\delta}^{\infty,I,S}=\bigcap_{n\ge1} U_{I_*-\delta}^{n,I,S}$ is Borel. By definition, $\Phi_t^{I,S}(U_{I_*-\delta}^{\infty,I,S})\subseteq U_{I_*-\delta}^{\infty,I,S}$ for every $t\ge0$.
	
	Suppose $m(U_{I_*-\delta}^{\infty,I,S})>0$. Since $\Phi_t^{I,S}$ is bi-Lipschitz, $m(\Phi_t^{I,S}(U_{I_*-\delta}^{\infty,I,S}))>0$ at every finite time. Also, $R>0$ almost everywhere by \eqref{c_6}. Thus \eqref{div-IS} gives, for almost every $t\ge0$,
		\[
		\frac{d}{dt}m(\Phi_t^{I,S}(U_{I_*-\delta}^{\infty,I,S}))
		=\int_{\Phi_t^{I,S}(U_{I_*-\delta}^{\infty,I,S})}\nabla\cdot F^{I,S}\,dm
		\ge c_4\kappa N\delta\int_{\Phi_t^{I,S}(U_{I_*-\delta}^{\infty,I,S})}R\,dm>0.
		\]
		By local absolute continuity, $m(\Phi_t^{I,S}(U_{I_*-\delta}^{\infty,I,S}))>m(U_{I_*-\delta}^{\infty,I,S})$ for every $t>0$, contradicting forward invariance.
\end{proof}

We now prove  Theorem \ref{themainthm-IS} from Theorem \ref{mainthm} and Proposition \ref{nodispersed-IS-qual}.

\begin{proof}[Proof of Theorem \ref{themainthm-IS}] 
	Choose a sequence $\{\delta_n\}_{n=1}^\infty$ in $(0,I_*)$ such that
	\[
	\kappa>\max\left\{\frac{2(2c_2)^{p/q}}{c_1c_3}\cdot\frac{\|\Omega\|_\infty}{{(I_*-\delta_n)}^{1+\frac pq}},\frac{2}{c_1c_3(\pi-\alpha_0)^p}\cdot \frac{\|\Omega\|_\infty}{{I_*-\delta_n}}\right\} \quad \forall n\ge 1
	\]
	and
	\[
	\lim_{n\rightarrow\infty}\delta_n=0.
	\]
	Since $\kappa>0$, Proposition \ref{nodispersed-IS-qual} tells us that for every $n\ge 1$ the set
	\[
	U_{I_*-\delta_n}^{\infty,I,S}=\{ \Theta^0\in \bbt^N: R(\Phi_t^{I,S}(\Theta^0))<I_*-\delta_n\mbox{ for all } t\ge 0\}
	\]
	has measure zero and thus the union
	\[
	U^{\infty,I,S}=\mathop{\bigcup}_{n=1}^\infty U_{I_*-\delta_n}^{\infty,I,S}
	\]
	has measure zero as well. So, for almost all initial data $\Theta^0\in \bbt^N\backslash U^{\infty,I,S}$, for each $n\ge 1$ there exists a finite time $t_n\ge 0$ such that
	\[
	R(\Phi^{I,S}_{t_n}(\Theta^0))\ge I_*-\delta_n,
	\]
	and we apply Theorem \ref{mainthm} at this time $t=t_n$ to conclude the following:
	\begin{enumerate}[(a)]
		\item By Theorem \ref{mainthm} (a), we have $\liminf_{t\to\infty}R(t)\ge \frac{c_3R(t_n)}{2}\ge \frac{c_3(I_*-\delta_n)}{2}$. By taking the limit $n\to \infty$ we obtain assertion (a) of Theorem \ref{themainthm-IS}.
		
		\item By Theorem \ref{mainthm} (b),
		\[
		\limsup_{t\to\infty}\theta_i(t)-\liminf_{t\to\infty}\theta_i(t)\le \sup_{t\ge t_1}\theta_i(t)-\inf_{t\ge t_1}\theta_i(t)<2\pi,
		\]
		proving assertion (b) of Theorem \ref{themainthm-IS}.
	\end{enumerate}
\end{proof}
To prepare for the proof of Theorem \ref{maincor-quant}, we give two estimates for the distribution of $R$ under $m$.
\begin{lemma}\label{lem:order-param-conc-IS}
	Assuming \eqref{c_7}, we have
	\begin{equation*}
		m\Big\{\{\theta_i^0\}_{i=1}^N\in [-\pi,\pi]^N:~\frac 1N\sum_{i=1}^N I(\theta_i^0)\le t\Big\}\le
		\left(\frac{\Gamma(1/r)}{\pi r^{1-1/r}}\left(\frac{e t}{c_5}\right)^{1/r}\right)^N,\quad t>0.
	\end{equation*}
	
	Assuming \eqref{c_4}, we have
	\begin{equation*}
		m\Big\{\{\theta_i^0\}_{i=1}^N\in [-\pi,\pi]^N:~\frac 1N\sum_{i=1}^N I(\theta_i^0)\le I_*-\delta\Big\}\le
		\exp\left(-\frac{2N\delta^2}{\|I\|^2_{\sup}}\right),\quad \delta\in (0,I_*).
	\end{equation*}
\end{lemma}
\begin{proof}
	Assuming \eqref{c_7}, we can compute
	\begin{align*}
		\mathbb{E}e^{-\lambda I(\theta_j^0)}&=\frac{1}{2\pi}\int_{-\pi}^\pi e^{-\lambda I(\theta)}d\theta \stackrel{\eqref{c_7}}{\le}\frac{1}{2\pi}\int_{-\pi}^\pi e^{-\lambda c_5 (\pi-|\theta|)^r}d\theta\le \frac{1}{\pi}\int_0^\infty e^{-\lambda c_5\theta^r}d\theta \\
		&= \frac{\Gamma(1/r)}{\pi r c_5^{1/r}}\lambda^{-\frac 1r}
		,\quad \lambda>0,
	\end{align*}
	so that by Lemma \ref{lem:extreme-close} with $M=0$,
	\[
	\mathbb{P}\left[\frac 1N\sum_{i=1}^NI(\theta_i^0)\le t\right]=\mathbb{P}\left[\frac 1N\sum_{i=1}^N(-I(\theta_i^0))\ge -t\right]\le \left(\frac{\Gamma(1/r)}{\pi r^{1-1/r}}\left(\frac{e t}{c_5}\right)^{1/r}\right)^N.
	\]
	
	On the other hand, assume \eqref{c_4}. Then
	\[
	0=\frac{1}{2\pi}\int_{-\pi}^\pi S'(\theta)d\theta \stackrel{\eqref{c_4}}{\ge}\frac{1}{2\pi}\int_{-\pi}^\pi c_4(I_*-I(\theta))d\theta =c_4(I_*-R^*),
	\]
	so that $I_*\le R^*$, where $R^*$ is defined as in \eqref{mu-pos}:
	\begin{equation*}\tag{\ref{mu-pos}}
		R^*=\frac{1}{2\pi}\int_{-\pi}^\pi I(\theta)d\theta.
	\end{equation*}
	The distribution $m$ means that we are independently and identically sampling $\theta_i^0$ according to the uniform Lebesgue distribution on $[-\pi,\pi]$, so $\frac 1N\sum_{j=1}^N I(\theta_j^0)$ is the sum of the independent random variables $\frac 1N I(\theta_j^0)$, $j=1,\cdots, N$. By the Hoeffding lemma, $\frac 1N I(\theta_j^0)$ is $\frac{\|I\|_{\sup}^2}{4N^2}$-subgaussian, so by independence, $\sum_{j=1}^N \frac 1N I(\theta_j^0)$ is $\frac{\|I\|_{\sup}^2}{4N}$-subgaussian. As $\mathbb{E}\sum_{j=1}^N \frac 1N I(\theta_j^0)=R^*$, we conclude
	\begin{align*}
		&m\left\{\{\theta_i^0\}_{i=1}^N\in [-\pi,\pi]^N:~\frac 1N\sum_{i=1}^N I(\theta_i^0)\le I_*-\delta\right\}\\
		&\le
		m\left\{\{\theta_i^0\}_{i=1}^N\in [-\pi,\pi]^N:~\frac 1N\sum_{i=1}^N I(\theta_i^0)\le R^*-\delta\right\}\\
		&\le \exp\left(-\frac{\delta^2}{2\cdot \|I\|^2_{\sup}/4N}\right)
		=\exp\left(-\frac{2N\delta^2}{\|I\|^2_{\sup}}\right).
	\end{align*}
\end{proof}
Next we obtain the following ingredient.
\begin{proposition}\label{prop:nodispersed-IS-quant}
	Consider the Winfree model \eqref{GenWinfree} with interaction functions $I$ and $S$ satisfying \eqref{c_4}, \eqref{c_5}, and \eqref{c_7}.
	Let $\kappa>0$, $N$, and $\Omega=(\omega_1,\cdots,\omega_N)$ be fixed, and consider the flow $\Phi_t^{I,S}$ generated by \eqref{vf-1-IS}-\eqref{vf-2-IS}. Then, for any $0<\delta\le I_*/2$ and $T\ge 0$, the open set 
	\[
	U_{\delta}^{T,I,S}\coloneqq \{\Theta^0\in\bbt^N: R(\Phi_t^{I,S}(\Theta^0))<\delta \mbox{ for all }0\le t \le T\}
	\]
	has measure
	%\[
	%m(U_{I_*-\delta}^{T,I,S})\le
	%\begin{cases}
	%    \exp\left(-\frac{2N\delta^2}{\|I\|^2_{\sup}}-c_4\kappa N\delta(I_*-\delta)T\right) &\mathrm{if~}\exp\left(-\frac{2\delta^2}{\|I\|^2_{\sup}}\right)> \frac{\Gamma(1/r)}{\pi r^{1-1/r}}\left(\frac{e\delta}{c_5}\right)^{1/r} \mathrm{~and~}T\le T_1,
	%\\
	%    \left(\frac{c_5\pi^r r^{r-1}}{\Gamma(1/r)^re\delta}+\frac{c_4c_5\pi^r r^r\kappa (I_*-\delta)}{\Gamma(1/r)^re(1+r)}(T-T_1)\right)^{-N/r},&\mathrm{if~}\exp\left(-\frac{2\delta^2}{\|I\|^2_{\sup}}\right)> \frac{\Gamma(1/r)}{\pi r^{1-1/r}}\left(\frac{e\delta}{c_5}\right)^{1/r}\mathrm{~and~}T>T_1,
	%\\
	%    \left(\exp\left(\frac{2r\delta^2}{\|I\|_{\sup}^2}\right)+\frac{c_4c_5\pi^r r^r\kappa (I_*-\delta)}{\Gamma(1/r)^re(1+r)}T\right)^{-N/r},&\mathrm{if~}\exp\left(-\frac{2\delta^2}{\|I\|^2_{\sup}}\right)\le \frac{\Gamma(1/r)}{\pi r^{1-1/r}}\left(\frac{e\delta}{c_5}\right)^{1/r},
	%\end{cases}
	%\]
	%where
	%$T_1 = \frac{1}{c_4\kappa N \delta (I_*-\delta)}\log\left(\left(1+\frac rN\right)\exp\left(-\frac{2N\delta^2}{\|I\|^2_{\sup}}\right)\left(\frac{\pi r^{1-1/r}}{\Gamma(1/r)}\left(\frac{c_5}{e\delta}\right)^{1/r}\right)^N-\frac rN\right)$.
	\begin{align*}
		&m(U_{\delta}^{T,I,S})\\
		&\le\left(\max\left\{\frac{c_5\pi^r r^{r-1}}{\Gamma(1/r)^re\delta},\exp\left(\frac{2r(I_*-\delta)^2}{\|I\|^2_{\sup}}\right)\right\}+\frac{c_4c_5\pi^r r^{r}}{e\Gamma(1/r)^r(1+r/N)}\kappa (I_*-\delta)T\right)^{-N/r}.
	\end{align*}
\end{proposition}
\begin{proof}
We begin by noting that
	\[
	U_{\varepsilon}^{0,I,S} =\{\Theta^0\in\bbt^N: R(\Theta^0)<\varepsilon\}, \quad \varepsilon>0,
	\]
	and estimate its measure to be the following, via Lemma \ref{lem:order-param-conc-IS}:
	\[
	m(U_\varepsilon^{0,I,S})\le \left(\frac{\Gamma(1/r)}{\pi r^{1-1/r}}\left(\frac{e \varepsilon}{c_5}\right)^{1/r}\right)^N.
	\]
	By definition, we have
	\[
	\Phi_t^{I,S}(U_{\delta}^{T,I,S})\subset U_{\delta}^{0,I,S},\quad \forall~ 0\le t\le T.
	\]
	By the fact that the divergence of a flow determines the rate of change of volume, we have for a.e.~ $0\le t\le T$
	\begin{align*}%\label{eq:div-ineq-IS-qual}
		\frac{d}{dt}m\left(\Phi_t^{I,S}\left(U_{\delta}^{T,I,S}\right)\right)
		&=\int_{\Phi_t^{I,S}\left(U_{\delta}^{T,I,S}\right)}(\nabla\cdot F^{I,S})(\Theta)dm(\Theta)
		\\
		&\stackrel{\mathclap{\eqref{div-IS}}}{\ge}c_4\kappa N \int_{\Phi_t^{I,S}\left(U_{\delta}^{T,I,S}\right)}R(I_*-R) dm(\Theta).
	\end{align*}

	Since $\Phi_t^{I,S}\left(U_{\delta}^{T,I,S}\right)\subset U^{0,I,S}_\delta$,
	\begin{align*}
		&\frac{d}{dt}m\left(\Phi_t^{I,S}\left(U_{\delta}^{T,I,S}\right)\right)\\
		&\ge c_4\kappa N(I_*-\delta)\int_{\Phi_t^{I,S}\left(U_{\delta}^{T,I,S}\right)}R dm(\Theta),\\
		&=c_4\kappa N(I_*-\delta)\int_{\Phi_t^{I,S}\left(U_{\delta}^{T,I,S}\right)}\int_0^\delta \mathbbm{1}_{R\ge s} dsdm(\Theta)\\
		&=c_4\kappa N(I_*-\delta)\int_0^\delta m\left(\Phi_t^{I,S}\left(U_{\delta}^{T,I,S}\right)\setminus  U^{0,I,S}_s\right) ds\\
		&\ge c_4\kappa N(I_*-\delta)\int_0^\delta \max\left\{0,m\left(\Phi_t^{I,S}\left(U_{\delta}^{T,I,S}\right)\right)-m\left( U^{0,I,S}_s\right)\right\} ds\\
		&\ge c_4\kappa N(I_*-\delta)\int_0^\delta \max\left\{0,m\left(\Phi_t^{I,S}\left(U_{\delta}^{T,I,S}\right)\right)-\left(\frac{\Gamma(1/r)}{\pi r^{1-1/r}}\left(\frac{e s}{c_5}\right)^{1/r}\right)^N\right\} ds\\
		&=c_4\kappa N(I_*-\delta)\frac{\pi^r r^{r-1}c_5}{\Gamma(1/r)^r e}\frac{1}{1+r/N}m\left(\Phi_t^{I,S}\left(U_{\delta}^{T,I,S}\right)\right)^{1+\frac rN},
	\end{align*}
	where in the last equality we used
	\[
	m\left(\Phi_t^{I,S}\left(U_{\delta}^{T,I,S}\right)\right)\le m\left( U^{0,I,S}_\delta\right)\le \left(\frac{\Gamma(1/r)}{\pi r^{1-1/r}}\left(\frac{e \delta}{c_5}\right)^{1/r}\right)^N.
	\]

	Solving this differential inequality along with the terminal condition
	\begin{align*}
		m\left(\Phi_T^{I,S}\left(U_{\delta}^{T,I,S}\right)\right)&\le m(U^{0,I,S}_{\delta})\\
		&\stackrel{\mathclap{\mathrm{Lemma~}\ref{lem:order-param-conc-IS}}}{\le} \min\left\{\left(\frac{\Gamma(1/r)}{\pi r^{1-1/r}}\left(\frac{e\delta}{c_5}\right)^{1/r}\right)^N,\exp\left(-\frac{2N(I_*-\delta)^2}{\|I\|^2_{\sup}}\right)\right\}
	\end{align*}
	gives the stated inequality.
	%\end{enumerate}
\end{proof}

We are now ready to prove Theorem \ref{maincor-quant}.
\begin{proof}[Proof of Theorem \ref{maincor-quant}]
	Under the condition
	\begin{equation*}\tag{\ref{eq:kappa-large-maincor-quant}}
		\kappa>\max\left\{\frac{4(4c_2)^{p/q}}{c_1c_3}\cdot\frac{\|\Omega\|_\infty}{{I_*}^{1+\frac pq}},\frac{4}{c_1c_3(\pi-\alpha_0)^p}\cdot \frac{\|\Omega\|_\infty}{{I_*}}\right\}.
	\end{equation*}
	we have from Theorem \ref{mainthm} that
	\begin{align*}
		&m\left\{\Theta^0\in [-\pi,\pi]^N:R(t)> \frac{c_3I_*}{4}~\forall t\ge T \mbox{ and }\sup_{t\ge T} \theta_i(t)-\inf_{t\ge T}\theta_i(t)<2\pi ~\forall i\in [N]\right\}\\
		&\ge m\Big\{\{\theta_i^0\}_{i=1}^N\in [-\pi,\pi]^N:~R(t)\ge I_*/2\mathrm{~for~some~}t\in [0,T]\Big\}\\
		&= 1-m\left(U_{I_*/2}^{T,I,S}\right)\\
		&\ge 1-\left(\exp\left(\frac{rI_*^2}{2\|I\|^2_{\sup}}\right)+\frac{c_4c_5\pi^r r^{r}}{2e\Gamma(1/r)^r(1+r/N)}\kappa I_*T\right)^{-N/r}
	\end{align*}
	where in the last inequality we used Proposition \ref{prop:nodispersed-IS-quant} with $\delta = \frac{I_*}{2}$.
	
	For the second assertion, assume \eqref{eq:kappa-large-maincor-quant}. If $\|\Omega\|_\infty=0$, Theorem \ref{mainthm} applies to every initial datum with $R_0>0$, and \eqref{c_7} shows that these data have full measure. Thus the desired event has measure one. Assume henceforth $\|\Omega\|_\infty>0$, and set
	\[
	\begin{aligned}
		\varepsilon_0&=\max\left\{
		\left(\frac{2(2c_2)^{p/q}\|\Omega\|_\infty}{c_1c_3\kappa}\right)^{1/(1+p/q)},
		\frac{2\|\Omega\|_\infty}{c_1c_3(\pi-\alpha_0)^p\kappa}
		\right\},\\
		C_0&=\frac{c_5\pi^r r^{r-1}}{e\Gamma(1/r)^r}.
	\end{aligned}
	\]
By \eqref{eq:kappa-large-maincor-quant}, we have $\varepsilon_0<I_*/2$. Choose
	$
	\varepsilon_0<\varepsilon<I_*/2.
	$
	If the trajectory reaches $R\ge\varepsilon$ by time $T$, then the strict coupling hypothesis of Theorem \ref{mainthm} holds at that time, and the theorem gives a phase range less than $2\pi$ on $[T,\infty)$. Consequently, Proposition \ref{prop:nodispersed-IS-quant}, applied with $\delta=\varepsilon$, gives
	\[
	\begin{aligned}
		&m\left\{\Theta^0\in[-\pi,\pi]^N:
		\sup_{t\ge T}\theta_i(t)-\inf_{t\ge T}\theta_i(t)<2\pi\ \text{for all }i\in[N]\right\}\\
		&\qquad\ge1-m(U_{\varepsilon}^{T,I,S})\\
		&\qquad\ge1-C_0^{-N/r}
		\left(\varepsilon^{-1}+\frac{c_4\kappa r I_*}{2(1+r/N)}T\right)^{-N/r}.
	\end{aligned}
	\]
	Here we retained the first term in the maximum in that proposition and used $I_*-\varepsilon\ge I_*/2$. Letting $\varepsilon\downarrow\varepsilon_0$ and substituting the definitions of $\varepsilon_0$ and $C_0$ yields the second bound of Theorem \ref{maincor-quant}.
\end{proof}

%%%%%%%%%%%%%%%%%%%%%%%%%%%%%%%%%%%%%%%%%%%%%%%%%%
\bibliographystyle{myalpha}
\bibliography{bib}

\end{document}